\documentclass[reqno]{amsart}

\usepackage{amsmath}
\usepackage{amsfonts}
\usepackage{amssymb,enumerate}
\usepackage{amsthm}
\usepackage[all]{xy}
\usepackage{rotating}
\usepackage{tikz}
\usetikzlibrary{matrix,arrows,decorations.pathmorphing}
\usepackage[draft = false]{hyperref}
\usepackage{color}

\theoremstyle{plain}
\newtheorem{lem}{Lemma}[section]
\newtheorem{cor}[lem]{Corollary}
\newtheorem{prop}[lem]{Proposition}
\newtheorem{thm}[lem]{Theorem}

\theoremstyle{definition}
\newtheorem{defn}[lem]{Definition}
\newtheorem{ex}[lem]{Example}
\newtheorem{question}[lem]{Question}

\newtheorem{disc}[lem]{Remark}

\newtheorem{construction}[lem]{Construction}

\newtheorem{fact}[lem]{Fact}

\newtheorem{notation}[lem]{Notation}

\newtheorem{assumption}[lem]{Assumption}

\newcommand{\D}{\mathcal{D}}

\newcommand{\cat}[1]{\mathcal{#1}}

\newcommand{\catd}{\cat{D}}

\newcommand{\cati}{\cat{I}}
\newcommand{\cata}{\cat{A}}

\newcommand{\catb}{\cat{B}}

\newcommand{\catib}{\cat{I}_B}

\newcommand{\catac}{\cat{A}_C}

\newcommand{\catbc}{\cat{B}_C}

\newcommand{\catic}{\cat{I}_C}

\newcommand{\pd}{\operatorname{pd}}

\newcommand{\id}{\operatorname{id}}

\newcommand{\icid}{\catic\text{-}\id}
\newcommand{\ibid}{\catib\text{-}\id}

\newcommand{\amp}{\operatorname{amp}}

\newcommand{\rhom}{\mathbf{R}\!\operatorname{Hom}}	
\newcommand{\lotimes}{\otimes^{\mathbf{L}}}
\newcommand{\HH}{\operatorname{H}}
\newcommand{\Hom}{\operatorname{Hom}}	

\newcommand{\spec}{\operatorname{Spec}}

\newcommand{\shift}{\mathsf{\Sigma}}

\newcommand{\ideal}[1]{\mathfrak{#1}}
\newcommand{\m}{\ideal{m}}

\newcommand{\p}{\ideal{p}}
\newcommand{\q}{\ideal{q}}

\newcommand{\fa}{\ideal{a}}

\newcommand{\comp}[1]{\widehat{#1}}

\newcommand{\supp}{\operatorname{Supp}}

\newcommand{\bbz}{\mathbb{Z}}
\newcommand{\bbn}{\mathbb{N}}

\newcommand{\from}{\leftarrow}
\newcommand{\xra}{\xrightarrow}
\newcommand{\xla}{\xleftarrow}

\newcommand{\vf}{\varphi}

\renewcommand{\geq}{\geqslant}
\renewcommand{\leq}{\leqslant}

\renewcommand{\hom}{\Hom}

\newcommand{\Ext}[4][R]{\operatorname{Ext}_{#1}^{#2}(#3,#4)}	
\newcommand{\Rhom}[3][R]{\mathbf{R}\!\operatorname{Hom}_{#1}(#2,#3)}	
\newcommand{\Lotimes}[3][R]{#2\otimes^{\mathbf{L}}_{#1}#3}

\renewcommand{\Hom}[3][R]{\operatorname{Hom}_{#1}(#2,#3)}

\newcommand{\LL}[2]{\mathsf\Lambda^{\ideal{#1}}(#2)}
\newcommand{\LLnp}[2]{\mathsf\Lambda^{\ideal{#1}}#2}

\newcommand{\DLL}[2]{\mathbf{L}\mathsf\Lambda^{\ideal{#1}}(#2)}
\newcommand{\DLLnp}[2]{\mathbf{L}\mathsf\Lambda^{\ideal{#1}}#2}

\newcommand{\RGnp}[2]{\mathbf{R}\mathsf\Gamma\!_{\ideal{#1}}#2}

\newcommand{\ssm}{\smallsetminus}

\renewcommand{\spec}[1][R]{\operatorname{Spec}(#1)}

\newcommand{\catdfb}{\catd^{\text{f}}_{\text{b}}}
\newcommand{\catdb}{\catd_{\text{b}}}
\renewcommand{\supp}{\operatorname{supp}}

\newcommand{\cosupp}{\operatorname{co-supp}}

\newcommand{\homciid}{\operatorname{CI}_{\operatorname{Hom}}\operatorname{-id}}
\newcommand{\cihom}{\operatorname{CI}_{\operatorname{Hom}}\operatorname{-}}

\numberwithin{equation}{lem}

\begin{document}
\bibliographystyle{amsplain}

\author{Keri Ann Sather-Wagstaff}
\address{Keri Ann Sather-Wagstaff, Framingham State University,
USA}
\email{ksatherwagstaff@framingham.edu.edu}
\urladdr{https://www.framingham.edu/our-people/keri-ann-sather-wagstaff-phd}

\author{Jonathan Totushek}
\address{Jonathan Totushek, University of Wisconsin Superior, USA}
\email{jtotushe@uwsuper.edu}
\urladdr{https://uwsuper.edu/about/faculty-staff-directory/totushek-jonathan/}

\title[Cohomology of localizations]{Cohomology of localizations of commutative, noetherian rings}




\begin{abstract}
We provide new insight into the (non)vanishing of $\Ext{}{R_{\p}}{-}$ where $\p$ is a prime ideal of a ring $R$ (nonzero, commutative, and noetherian with identity). To this end, we show how a construction of Nagata yields a ring $R$ such that $\pd_R(R_\p)=\infty$ for every prime $\p$. Then we show that if $X$ is a chain complex over an arbitrary ring $R$ and $\delta$ is an integer that bounds the homological vanishing of $\Rhom{R_\p}{X}$ for all $\p$, then $\delta$ also bounds the homological vanishing of $X$; the proof uses resolutions by flat cotorsion modules, and the result yields decent results for Foxby classes.
\end{abstract}

\maketitle


\section{Introduction}\label{sec260518a}

Within this paper, let $R$ be a nonzero commutative, noetherian ring with identity.

\

The purpose of this work is to provide new insight into the (non)vanishing of $\Ext{}{R_{\p}}{-}$ where $\p$ is a prime ideal of $R$. In the notation of derived categories,  we are investigating $\Rhom{R_\p}{-}$. 
We approach this from two different perspectives.

In Section~\ref{sec260518b}, we come at this by way of example. Specifically, we show how a construction of Nagata~\cite{nagata:lr} yields a ring $R$ such that $\pd_R(R_\p)=\infty$ for every prime $\p$. Our proof of this result is a slight variation on Osofsky's~\cite[6.7 Corollary]{MR0224606}.

In Section~\ref{sec260518c}, we turn to understanding some finer aspects of $\Rhom{R_\p}{-}$. Our main result there, Corollary~\ref{210928.2}, shows that when $\dim(R)<\infty$ and $X$ is an $R$-complex, if $\delta$ is an integer that bounds $\Rhom{R_\p}{X}$ above or below for all $\p$, then $\delta$ can also be used to bound $X$ above or below. This result relies heavily on Thompson's semi-flat-cotorsion replacements~\cite{thompson:msfc}.

Section~\ref{sec260815a} is focused on consequences for Foxby classes.
We show in Theorems~\ref{210709.1} and~\ref{210914.1} how 
Corollary~\ref{210928.2}
yields 
descent
results (or co-local/global principles) for these classes 
using $\Rhom{R_\p}{-}$.

We conclude with Section~\ref{sec260815b} which considers a non-local version of our CI-Hom-injective dimension from~\cite{sather:cihid}. The main result of that section is Theorem~\ref{thm260816a}, which 
uses the main results of  Section~\ref{sec260815a} to obtain
a version of Foxby equivalence~\ref{fact260816a} for this construction.

\section{A Ring Where Every Localization at a Prime Has Infinite Projective Dimension}\label{sec260518b}

\begin{assumption}
In this section, let $k$ be a field such that $|k|\geq\aleph_\omega$, that is, such that $|k|>\aleph_n$ for all $n\in\bbn$.
One can construct such a field as follows. Let $k_0$ be any field, let $\mathbb T$ be a set of variables with $|\mathbb T|\geq\aleph_\omega$,
and let $k$ be the field of fractions of the polynomial ring $k[\mathbb T]$.
\end{assumption}

The main result of this section is Theorem~\ref{thm171015a}, where we show that the following ring satisfies
$\pd_R(R_{\p})=\infty$
for every  $\p\in\spec$.

\begin{construction}[\protect{Nagata~\cite[Appendix A1, Example 1]{nagata:lr}}]\label{con171018a}
Let $d_1,d_2,d_3,\ldots\in \bbn$ be such that $\lim_{n\to \infty}d_n=\infty$.
Consider a countable set of variables $$\mathbb X=\{X_{n,i}\mid n\in\bbn, i=1,\ldots,d_n\}$$
and set $S=k[\mathbb X]$.
For each $n\in\bbn$, consider the prime ideal $\p_n=(X_{n,1},\ldots,X_{n,d_n})S$.
Take the multiplicatively closed set $U=\bigcap_{n=1}^\infty (S\ssm\p_n)$, and set $R=U^{-1}S$.
By construction, $R$ is an integral domain.
Let $Q$ denote the field of fractions of $R$.

Nagata shows that $R$ is noetherian with $\dim(R)=\infty$. 
Furthermore, for each $n\in\bbn$, the ideal $\m_n=\p_n R=(X_{n,1},\ldots,X_{n,d_n})R$ is maximal
(in fact, these are the only maximal ideals of $R$)
and the localization $R_{\m_n}\cong S_{\p_n}$ is a regular local ring of dimension $d_n$
\end{construction}

\begin{disc}
We note that two properties of 
the ring $R$ from Construction~\ref{con171018a} 
are necessary for it to satisfy
$\pd_R(R_{\p})=\infty$
for every  $\p\in\spec$. First is the condition $\dim(R)=\infty$. Indeed,
a result of Jensen~\cite{jensen:vl} and Raynaud and Gruson~\cite{raynaud:cpptpm}  says that 
every flat $R$-module $F$ satisfies
$\pd_R(F)\leq\dim(R)$. In particular, 
if 
$\dim(R)<\infty$ 
(e.g., if $R$ is local), then 
$\pd_R(R_\p)<\dim(R)<\infty$ for very prime $\p$.

Our second necessary condition is $|R|\geq\aleph_\omega$.
Indeed, building from work of Kaplansky~\cite{MR0194454}, 
Matlis~\cite{MR0116044},
and Osofsky~\cite{MR0224606},
Gruson and Jensen~\cite[Theorem~7.10]{MR633523}
prove that if $|R|\leq\aleph_n$ for some $n\in\bbn=\{1,2,\ldots\}$ 
then every flat $R$-module $F$ satisfies
$\pd_R(F)\leq n$. 
\end{disc}

\begin{lem}\label{lem171015a}
The ring $R$  of Construction~\ref{con171018a}
satisfies
$\pd_{R_{\m_n}}(Q)=d_n$ for all $n\in \bbn$.
\end{lem}

\begin{proof}
It is straightforward to show that $|Q|=|R|=|k|$.
Thus, the desired conclusion follows from~\cite[6.5 Corollary]{MR0224606}.
\end{proof}

Our next proof is a variation on that of~\cite[6.7 Corollary]{MR0224606}.

\begin{prop}\label{prop171015a}
The ring $R$ of Construction~\ref{con171018a}
satisfies
$\pd_R(Q)=\infty$.
\end{prop}

\begin{proof}
Since we have
$\pd_R(Q)\geq \pd_{R_{\m_n}}(Q)=d_n$,
the assumption $\lim_{n\to \infty}d_n=\infty$  yields the desired conclusion.
\end{proof}

\begin{thm}\label{thm171015a}
The ring $R$ of Construction~\ref{con171018a}
is a noetherian integral domain $R$ such that
for every  $\p\in\spec$ we have $\pd_R(R_{\p})=\infty$.
\end{thm}

\begin{proof}
Suppose by way of contradiction that $\p\in\spec$ satisfies $p=\pd_R(R_{\p})<\infty$.
The local ring $R_{\p}$ is regular, say with Krull dimension $q=\dim(R_{\p})<\infty$.
Osofsky's~\cite[6.5 Corollary]{MR0224606} shows that 
$\pd_{R_{\p}}(Q)= q$. 
A routine spectral sequence (or derived category) argument shows that
$\pd_R(Q)\leq p+q<\infty$, contradicting Proposition~\ref{prop171015a}.
\end{proof}

\begin{disc}\label{disc171112a}
Let $R$ be the ring of Construction~\ref{con171018a}.
Theorem~\ref{thm171015a} implies that there is an $R$-module $M$ such that 
$\sup\{i\in\bbz\mid\Ext iQM\neq 0\}=\infty$.
Indeed, for each $n\in\bbn$, there is an $R$-module $M_n$ such that
$\sup\{i\in\bbz\mid\Ext iQM\neq 0\}\geq n$.
Thus, the module $M=\prod_{n=1}^\infty M_n$ satisfies the desired condition.
It is natural to ask whether there is a down-to-earth module $M$ that has this property.
To identify a candidate for such an $M$, recall that if $N$ is a finitely generated $R$-module of finite projective dimension, then
one has $\pd_R(N)=\sup\{i\in\bbz\mid\Ext iNR\neq 0\}$
that is, $M=R$ is a natural candidate.
Note that the proof of Theorem~\ref{thm171015a} shows that
if $\sup\{i\in\bbz\mid\Ext iQR\neq 0\}=\infty$,
then $\sup\{i\in\bbz\mid\Ext i{R_\p}R\neq 0\}=\infty$
for all $\p\in\spec$.
Thus, we pose the following.
\end{disc}

\begin{question}\label{question171020a}
With $R$ and $Q$ as in Construction~\ref{con171018a}, do we have 
$$
\sup\{i\in\bbz\mid\Ext iQR\neq 0\}=\infty?$$
\end{question}

To show how little we know about Question~\ref{question171020a}, we pose the following.

\begin{question}\label{question171112a}
With $R$ and $Q$ as in Construction~\ref{con171018a}, do we have 
$\Ext{i}QR\neq 0$ for some $i$?
\end{question}

In the language of Benson, Iyengar, and Krause~\cite{benson:csc},
Question~\ref{question171112a} asks whether the 0-ideal is in the (small) co-support of the ring $R$. See Section~\ref{sec260518c} as well as Sather-Wagstaff and Wicklein~\cite{sather:scc} and Thompson~\cite{thompson:ccfgmcnr}.
Co-support computations are particularly subtle. 
In particular, for a given noetherian integral domain $R$ with field of fractions $Q$,
the question of 
whether $\Ext{i}QR\neq 0$ for some $i$
is hard in general.
Nakamura~\cite[Theorem~1.1 and Corollary~1.2]{MR4007503} answers this if $R$ is an affine ring over a field, e.g., if $R$ is a polynomial ring over a field: in this case $\Ext{i}QR\neq 0$ for some $i$. Moreover, he identifies certain values of $i$ that give $\Ext{i}QR\neq 0$ in~\cite[Section~4]{MR4007503}. As he notes, though, that one cannot then conclude the same behavior for localizations of $R$~\cite[Question~2.5]{MR4007503}.
%
%
See also Thorup~\cite{MR3282136} for more about this question.

\section{Cohomology of Localizations}\label{sec260518c}

The results of the previous section consider $\Rhom{R_\p}{-}$ and $\Ext{}{R_\p}{-}$ somewhat obliquely via $\pd_R(R_\p)$. In this section, we approach them more directly. 
Our main result here is Corollary~\ref{210928.2} which shows that when $\dim(R)<\infty$ and $X$ is an $R$-complex, if $\delta$ is an integer that bounds $\Rhom{R_\p}{X}$ above or below for all $\p$, then $\delta$ can also be used to bound $X$ above or below. This result relies heavily on Thompson's semi-flat-cotorsion replacements~\cite{thompson:msfc}, which we recall within the following summary of some assumptions and background material.

We follow the homological conventions of Christensen~\cite{christensen:scatac}. Thus, we index $R$-complexes  homologically $X=\cdots\xra{\partial^X_{i+1}}X_i\xra{\partial^X_i}X_{i-1}\xra{\partial^X_{i-1}}\cdots$, and the quantities $\inf(X)$ and $\sup(X)$ are the infimum and supremum, respectively, of the set $\{i\in\bbz\mid X_i\neq 0\}$, with the conventions $\sup(\emptyset)=-\infty$ and $\inf(\emptyset)=\infty$. 
Our homological indexing says that $\Ext iXY=\HH_{-i}(\Rhom XY)$, so in Corollary~\ref{210928.2} we have $\inf(\Rhom XY)=-\sup\{i\in\bbz\mid\Ext iXY\neq 0\}$. The derived category of $R$-complexes is denoted $\D(R)$, the subcategory of all $X$ with $\HH_i(X)=0$ for $|i|\gg 0$ is $\catdb(R)$, and the subcategory of all $X$ with $\bigoplus_i\HH_i(X)$ finitely generated is $\catdfb(R)$.

For an ideal $\fa\subseteq R$, we let $\mathsf\Lambda^\fa$ and $\mathsf\Gamma\!_\fa$ denote the $\fa$-adic completion and torsion functors, respectively. Their left- and right-derived functors are 
$\mathbf L\mathsf\Lambda^\fa$ and $\mathbf R\mathsf\Gamma\!_\fa$. 

Recall that an $R$-module $C$ is \emph{cotorsion} if $\Ext{1}{F}{C}=0$ for every flat $R$-module $F$.
See Enochs and Jenda~\cite{enochs:rha} for background information on flat cotorsion modules, e.g., \cite[Theorem~3.3.14, Remark~3.3.15, and Theorem~5.3.28(3)]{enochs:rha} which show that every flat cotorsion $R$-module has the form $\prod_\p\LL{p}{R_\p^{(A_\p)}}$
for index sets $A_{\p}$.

By Nakamura and Thompson~\cite[Theorem A.6]{nakamura:msfcrc} each $R$-complex $X$ has a semi-flat-cotorsion replacement. In particular, this is a complex $F \simeq X$ of flat cotorsion $R$-modules such that $\rhom_R(G, X)\cong \hom{G}{F}$ for any flat $R$-module $G$. 
 
Recall that the (small) co-support 
of an $R$-complex $M$ is
\begin{align*}
\cosupp_R(M)&=\{\p\in\spec\mid\Rhom{\kappa(\p)}M\not\simeq 0\}
\end{align*}
where $\kappa(\p)=R_\p/\p_\p$. See~\cite{benson:csc,sather:scc,thompson:ccfgmcnr} for background information on this set.
Flat cotorsion modules and co-support are connected via~\cite[p.~592]{nakamura:msfcrc}: For each $\p\in \spec$ and each index set $A_\p$, we have
$$\cosupp_R\biggl(\prod_{\p} \LL p{R^{(A_{\p})}}\biggr) = \{\p \mid A_{\p} \neq \emptyset\}$$

We use the following set from~\cite{nakamura:msfcrc} extensively.

\begin{notation}
\label{220806.1}
Given an complex $F$ of flat cotorsion $R$-modules, set 
$$W=\bigcup_{i\in \bbz} \cosupp F_i.$$
\end{notation}

\begin{disc}
For a complex $F$ of flat cotorsion $R$-modules, we have $\cosupp_R(F)\subseteq W$, but the containment may be proper, by~\cite[Lemma~5.1 and Example~5.11]{nakamura:msfcrc}.
\end{disc}

The following is used in the proof of Theorem~\ref{210928.1}.

\begin{disc}\label{disc260801a}
Let $X$ be an $R$-complex. Then for primes $\p$ and $\q$, we have 
\begin{align*}
\DLL{q}{-}
&\simeq\Rhom{\RGnp qR}{-}
\end{align*}
as documented by Lipman, et al.~\cite{lipman:lhcs,lipman:llcd},
and hence 
\begin{align*}
\DLL{q}{\Rhom{R_\p}{X}}
&\simeq\Rhom{\RGnp{q}{R}}{\Rhom{R_\p}{X}} \\
&\simeq\Rhom{\Lotimes{R_\p}{\RGnp{q}{R}}}{X}\\
&\simeq\Rhom{R_\p}{\Rhom{{\RGnp{q}{R}}}X}\\
&\simeq\Rhom{R_\p}{\DLLnp qX}.
\end{align*}
Hence, if $\inf(\Rhom{R_\p}{X})\geq\delta$, then a semi-flat replacement for $\Rhom{R_\p}{X}$ to compute
$\DLL{q}{\Rhom{R_\p}{X}}$
shows that 
\begin{equation}
\label{eq260801a}
\inf(\Rhom{R_\p}{\DLLnp qX})
=\inf(\DLL{q}{\Rhom{R_\p}{X}})\geq\delta.
\end{equation}
Similarly, if $\sup(\Rhom{R_\p}{X})\leq\delta$, then use, e.g.,~\cite[(1.3.3)]{christensen:scatac}
to deduce the second step in the next sequence 
\begin{align}
\sup(\Rhom{R_\p}{\DLLnp qX})
&=\sup(\Rhom{\RGnp{q}{R}}{\Rhom{R_\p}{X}})\notag\\
&\leq\sup(\Rhom{R_\p}{X})-\inf(\RGnp qR)\notag\\
&\leq\delta+\dim(R);\label{eq260801j}
\end{align}
the last step  is from the assumption $\sup(\Rhom{R_\p}{X})\leq\delta$ with Grothendieck's vanishing result 
$$-\inf(\RGnp qR)=\sup\{i\in\bbz\mid\HH^i_\q(R)\neq 0\}\leq\dim(R).$$

Let $F$ be a complex of flat cotorsion modules. Then by~\cite[(1.13) and~(1.14)]{nakamura:msfcrc} so are the complexes $\DLLnp qF\simeq\LLnp qF$ and $\Rhom{R_\p}{F}\simeq\Hom{R_\p}{F}$,  hence so is
\begin{equation}
\label{eq260801b}
\Rhom{R_\p}{\DLLnp qF}
\simeq\Rhom{R_\p}{\LLnp qF}
\simeq\Hom{R_\p}{\LLnp qF}.
\end{equation}
If $\inf(\Hom{R_\p}{F})\geq\delta$, then $\inf(\Rhom{R_\p}{F})=\inf(\Hom{R_\p}{F})\geq\delta$ and so~\eqref{eq260801a} and~\eqref{eq260801b} imply that
\begin{equation}
\label{eq260801c}
\inf(\Hom{R_\p}{\LLnp qF})
=\inf(\Rhom{R_\p}{\DLLnp qX})
\geq\delta.
\end{equation}
On the other hand, if $\sup(\Hom{R_\p}{F})\leq\delta$, then~\eqref{eq260801j} and~\eqref{eq260801b} imply that 
\begin{equation}
\label{eq260801k}
\sup(\Hom{R_\p}{\LLnp qF})
=\sup(\Rhom{R_\p}{\DLLnp qX})
\leq\delta+\dim(R).
\end{equation}
\end{disc}

The next theorem is the first main result of this section. It shows how bounds on the homology of $\hom{R_{\p}}{F}$ can provide bounds on the homology of $F$. See Theorems~\ref{210709.1} and~\ref{210914.1} below for applications. We discuss the assumption $\dim(W)<\infty$, which is automatic if $\dim(R)<\infty$, at the end of the section.

\begin{thm}
\label{210928.1}
Let $F$ be a complex of flat cotorsion $R$-modules with $\dim(W)<\infty$.
\begin{enumerate}[\rm(a)]
\item \label{210928.1a}
If $\delta\in\bbz$ satisfies $\inf(\Hom{R_{\p}}F) \geq \delta$ for all $\p\in \spec$, then $\inf(X) \geq \delta-\dim(W)$. 
\item \label{210928.1b}
Thus, we have
$$\inf(F)\geq\inf\{\inf(\Hom{R_{\p}}F)\mid\p\in\spec\}-\dim(W).$$
\end{enumerate}
\end{thm}

\begin{proof} 
If $\dim (W)=0$, then $F \cong \prod_{\p\in W} T_{\p}$ where each $T_{\p}$ consists of flat cotorsion modules with co-supports in $\{\p\}$, by~\cite[(1.18)]{nakamura:msfcrc}.
Moreover, for any $\p \in W$, we have $\hom{R_{\p}}{F}\cong T_{\p}$ by~\cite[(1.14)]{nakamura:msfcrc}.
Therefore, we conclude that 
$$\inf(F)=\inf\biggl(\prod_{\p\in W} T_{\p}\biggr)
=\inf\{\inf(T_\p)\mid\p\in W\}
=\inf\{\inf(\hom{R_{\p}}{F})\mid\p\in W\}
$$
as desired.

By way of induction, suppose that $n=\dim (W) >0$. Let $W'$ be the set of maximal elements in $W$ with respect to inclusion. Set $W'' = W \ssm W'$. Then $\dim(W')=0$ and $\dim (W'')=n-1$.
Consider the complex 
$$F'=\prod_{\q\in W'}\LLnp qF
$$
which is a complex of flat cotorsion modules with co-support of each $F'_i$ in $W'$.
By assumption, we have
\begin{equation}
\label{eq260801d}
\inf(\hom{R_{\p}}{F})\geq\delta
\end{equation}
for  all $\p$,
so~\eqref{eq260801c} says
$\inf(\Hom{R_\p}{\LLnp qF})
\geq\delta$
for all $\p$.
Thus, we have
\begin{equation}
\label{eq260801e}
\inf(\Hom{R_\p}{F'})
=\inf\biggl(\prod_{\q\in W'}\Hom{R_\p}{\LLnp qF})\biggr)
\geq\delta
\end{equation}
so the base case implies that \begin{equation}
\label{eq260801f}
\inf(F')\geq\delta\geq\delta-\dim(W).
\end{equation}

By~\cite[(1.17)]{nakamura:msfcrc},  
we have the following degreewise split (but not necessarily split) exact sequence
\begin{equation}
	0 \to F'' \to F \to F' \to 0
\label{eq260703a}
\end{equation}
where $F''$ is a complex of flat cotorsion modules with co-support of each $F''_i$ in $W''$.
So, for each $\p\in\spec$,  applying $\Hom{R_\p}{-}$ 
gives the next exact sequence
\begin{equation}
\label{eq260703b}
	0 \to \hom{R_{\p}}{F''} \to \hom{R_{\p}}{F} \to \hom{R_{\p}}{F'} \to 0.
\end{equation}
A long exact sequence argument on~\eqref{eq260703b} using~\eqref{eq260801d} and~\eqref{eq260801e} gives
\begin{equation}
\label{eq260801g}
\inf(\hom{R_{\p}}{F''})\geq\delta-1
\end{equation}
for  all $\p$.
Since $\dim(W'')=\dim(W)-1$ our induction hypothesis implies that
\begin{equation}
\label{eq260801h}
\inf(F'')\geq \delta-1-\dim(W'')=\delta-\dim(W).
\end{equation}
A long exact sequence argument on~\eqref{eq260703a} using~\eqref{eq260801f} and~\eqref{eq260801h} gives
$\inf(F)\geq \delta-\dim(W)$, as desired.
\end{proof}

The condition $\dim(W)=0$ in the base case of the preceding proof may feel esoteric, so here is a concrete instance.

\begin{ex}\label{ex260815a}
Let $W$ be a collection of maximal ideals. For each $\m\in W$, let $X_\m$ be an $R$-complex such that $\HH_i(X_\m)$ is $\m$-adically complete for each $i\in\bbz$, and let $L(\m)\xra\simeq X_\m$ be an semi-free resolution over $R$. For instance, $L(\m)$ could be a free resolution of an $\m$-adically complete $R$-module like $R/\m^n$. Then the complex $T_\m:=\LL{m}{L(\m)_\m}\cong\LL{m}{L(\m)}\simeq\DLL{m}{X_\m}$ consists of completions of free $R_\m$-modules, so is a complex of flat cotorsion $R$-modules with cosupports in $\{\m\}\subseteq W$. Furthermore, by~\cite[Fact~2.5.2]{sather:afc} the natural morphism $X_\m\to\DLL{m}{X_\m}$ is an isomorphism in $\catd(R)$, so $X_\m\simeq\DLL{m}{X_\m}\simeq T_\m$. 
It follows that the complex $F:=\prod_{\m\in W}T_\m\simeq \prod_{\m\in W}X_\m$ 
is a complex of flat cotorsion $R$-modules with supports in $W$ where $\dim(W)=0$ by assumption. 
\end{ex}

The next result is proved like Theorem~\ref{210928.1} using~\eqref{eq260801k}.

\begin{thm}
\label{210928.1'}
Let $F$ be a complex of flat cotorsion $R$-modules, and assume that $\dim(R)<\infty$. 
\begin{enumerate}[\rm(a)]
\item \label{210928.1'a}
If $\delta\in\bbz$ satisfies
$\sup(\Hom{R_{\p}}F) \leq \delta$ for all $\p\in \spec$, then $\sup(F) \leq \delta+\dim(W)\cdot\dim(R)$. 
\item \label{210928.1'b}
Thus, we have
$$\sup(F)\leq\sup\left\{\sup(\Hom{R_{\p}}F)\mid\p\in\spec\right\}+\dim(W)\cdot\dim(R).$$
\end{enumerate}
\end{thm}

Here is the main result of this section.

\begin{cor}
\label{210928.2}
	Let $X\in\catd(R)$ and $\delta\in\bbz$, and assume that $\dim(R)<\infty$. 
    \begin{enumerate}[\rm(a)]
    \item \label{210928.2a}
    If $\inf(\rhom_R(R_{\p},X)) \geq \delta$ for all $\p\in \spec$, then $\inf(X) \geq \delta-\dim(R)$. 
    \item \label{210928.2b}
    If $\sup(\rhom_R(R_{\p},X)) \leq \delta$ for all $\p\in \spec$, then $\sup(X) \leq \delta+\dim(R)^2$. 
    \item \label{210928.2c}
    We have
\begin{align}
\inf(X)&\geq\inf\{\inf(\rhom_R(R_{\p},X))\mid\p\in\spec\}-\dim(R)\label{eq260708a}
\\
\sup(X)&\leq\sup\{\sup(\rhom_R(R_{\p},X))\mid\p\in\spec\}+\dim(R)^2. \label{eq260708b}
\end{align}
\end{enumerate}\end{cor}

\begin{proof}
Apply Theorems~\ref{210928.1} and~\ref{210928.1'} to a semi-flat-cotorsion replacement for $X$.
\end{proof}

The next example shows that the bounds in the preceding three results are sharp, at least when $\dim(W)$ is small.

\begin{ex}\label{ex260809a}
Let $k$ be a field.

(a) Set $R=k$. Every $k$-module is trivially flat and cotorsion. The only prime ideal of $R$ is $\p=0$, and we have $\Rhom{R_\p}{F}\simeq\hom{R_\p}{F}\simeq F$
so the bounds in Theorem~\ref{210928.1}\eqref{210928.1b}, Theorem~\ref{210928.1'}\eqref{210928.1b}, 
and Corollary~\ref{210928.2}\eqref{210928.2c}
are trivially sharp in this example. 

(b) More generally, if $\dim(W)=0$, then the proof of Theorem~\ref{210928.1} shows that 
$$F\cong\prod_{\p\in W}\Hom{R_\p}{F}\cong\!\!\!\!\prod_{\p\in \spec}\!\!\!\!\Hom{R_\p}{F}\simeq\!\!\!\!\prod_{\p\in \spec}\!\!\!\!\Rhom{R_\p}{F}.$$ (The proof shows that we need not assume $\dim(R)<\infty$ in Theorem~\ref{210928.1'} in this case.) This shows that the bounds in Theorems~\ref{210928.1}\eqref{210928.1b} and~\ref{210928.1'}\eqref{210928.1'b} are sharp in this case, as are the bounds in Corollary~\ref{210928.2}\eqref{210928.2c} when $\dim(R)=0$.

(c) Consider the polynomial ring $R=k[T]$ 
with the complex $X=R$. For each non-empty multiplicatively closed subset $U\subset R$, we have $\Hom{U^{-1}}{R}=0$. In particular, this gives $\Ext{0}{R_\p}{R}=0$ for all $\p\in\spec$. Since $R$ is a PID, it has injective dimension 1 over itself; with the preceding sentence, this gives $\Ext{i}{R_\p}{R}=0$ for all $i\neq 1$ and all $\p$. So, $\Rhom{R_\p}{R}\simeq\shift^{-1}\Ext{1}{R_\p}{R}$, for all $\p$. Thorup~\cite{MR3282136}, e.g., shows that $\Ext{1}{Q}{R}\neq 0$ where $Q$ is the field of fractions of $R$, so $\Rhom{Q}{\Rhom{R_\p}{R}}\simeq\Rhom{Q}{R}\not\simeq 0$.
It follows that $\Rhom{R_\p}{R}\not\simeq 0$, which lives in homological degree $-1$, so 
$$\inf(\Rhom{R_\p}{R})=-1=\sup(\Rhom{R_\p}{R})$$ 
for all $\p$.
It follows that~\eqref{eq260708a} has the form $0\geq -1-1=-2$, and~\eqref{eq260708b} has the form $0\leq -1+1=0$. 
In particular, the inequality~\eqref{eq260708b} is sharp for this example, but~\eqref{eq260708a} is not.

The condition $\Ext{1}{Q}{R}\neq 0$ shows that $\langle 0\rangle\in\cosupp_R(R)$. Each prime $\p\neq 0$ is principal $\p=\langle f\rangle$ such that the short exact sequence $0\to R\xra f R\to R/\p\to 0$ is non-split, so $\Ext{1}{\kappa(\p)}{R}\cong\Ext{1}{R/\p}{R}\neq 0$ shows that $\p\in\cosupp_R(R)$. Thus, we have $\cosupp_R(R)=\spec$. Moreover, if $F\simeq R$ is a semi-flat cotorsion replacement, then $\spec=\cosupp_R(R)\subseteq W\subseteq\spec$ which implies that $W=\spec$.
Also, $\Hom{R_\p}{F}\simeq\Rhom{R_\p}{R}$ for all $\p\in\spec$,
so Theorem~\ref{210928.1'}\eqref{210928.1'b}
is sharp in this example, but
Theorem~\ref{210928.1}\eqref{210928.1b}
is not.

(d) It is not clear how to find an example with $\dim(W)\geq 1$ where the bound in Theorem~\ref{210928.1}\eqref{210928.1b} is sharp, and similarly for~\eqref{eq260708a} with $\dim(R)\geq 1$.
Also unclear is what happens 
in Theorem~\ref{210928.1'}\eqref{210928.1'b} and~\eqref{eq260708b}
when $X=R=k[T_1,\ldots,T_n]$ with $n\geq 2$. 

(e) 
The argument in part~(c) above does not work for the local ring $k[T]_{\langle T\rangle}$. Indeed, while we still have $\Rhom{R_{\langle 0\rangle}}{R}\simeq\shift^{-1}\Ext{1}{R_{\langle 0\rangle}}{R}\not\simeq 0$,
this ring is local with $\Rhom{R_{\langle T\rangle}}{R}\simeq\Rhom{R}{R}\simeq R$.
so~\ref{210928.1'}\eqref{210928.1'b}
and~\eqref{eq260708b} have the form $0\leq 1$.

Neither does the argument in part~(c)  work for the power series ring $R=k[\![T]\!]$ because (i) $R=\widehat R^{\langle T\rangle}$ implies that $R$ is flat cotorsion over itself, so $\Rhom{Q}{R}\simeq 0$, and (ii) $\Rhom{R_{\langle T\rangle}}{R}\simeq R$. 
\end{ex}

\begin{disc}
A naive approach to trying to improve these results leads to a pitfall that is worth noting. 

Let us try to improve Corollary~\ref{210928.2}\eqref{210928.2a}.
To this end, 
Let $X\in\catd(R)$ and $\delta\in\bbz$, and assume that $\dim(R)<\infty$
and $\inf(\rhom_R(R_{\p},X)) \geq \delta$ for all $\p\in \spec$. 
Then Corollary~\ref{210928.2}\eqref{210928.2a} implies that $\inf(X)>-\infty$. In particular, $X$ has a semi-flat replacement $G\simeq X$ such that $G_i=0$ for all $i<\inf(X)$. One may be tempted to conclude from this that $X$ has a semi-flat-cotorsion replacement $F\simeq X$ such that $F_i=0$ for all $i<\inf(X)$, then use $F$ to compute $\Rhom{R_\p}{X}$.
The problem is that semi-flat-cotorsion replacements $F\simeq X$ may have $F_i\neq 0$ for some $i<\inf(X)$; moreover, a minimal one may exhibit this non-vanishing behavior, implying that \emph{every} semi-flat-cotorsion replacements $F\simeq X$ will have $F_i\neq 0$ for some $i<\inf(X)$. For instance, in~\cite[Theorem~4.6]{nakamura:msfcrc}, we see that the minimal semi-flat-cotorsion replacement $F$ for $R$ itself can live in degrees $d$ to $-d$. Moreover, for $R=k[T]_{\langle T\rangle}$ with field of fractions $Q$, computing $\Ext{1}{Q}{R}\neq 0$ using such a resolution shows that $F_{-1}\neq 0$. 
\end{disc}

\section{Foxby Classes}\label{sec260815a}

Our next results are stated in terms of Auslander and Bass classes, also known as Foxby classes, \emph{\`a la}~\cite{christensen:scatac}. 
We show in Theorems~\ref{210709.1} and~\ref{210914.1} how the bounds from the previous section yield decent results (or co-local/global principles) for these classes.

\begin{defn}
A \emph{semidualizing} $R$-complex is a complex $C\in\catdfb(R)$ such that the natural morphism $R\to\Rhom{C}{C}$ in $\catd(R)$ is an isomoprhism. 
The \emph{Auslander class} of $C$ is the class of all $R$-complexes $X\in\catdb(R)$ with $\Lotimes{C}{X}\in\catdb(R)$ such that the natural morphism $X\to\Rhom{C}{\Lotimes{C}{X}}$ in $\catd(R)$ is an isomorphism.
The \emph{Bass class} of $C$ is the class of all $R$-complexes $X\in\catdb(R)$ with $\Rhom{C}{X}\in\catdb(R)$ such that the natural morphism $\Lotimes{C}{\Rhom{C}{X}}\to X$ in $\catd(R)$ is an isomorphism.
\end{defn}

\begin{fact}[\protect{Foxby equivalence~\cite[Theorem~4.6]{christensen:scatac}}]
\label{fact260816a}
Let $X,C\in\catdb(R)$ with $C$ semidualizing. 
\begin{enumerate}[(a)]
\item 
\label{fact260816a1}
The functors $\Lotimes{C}{-}$ and $\Rhom{C}{-}$ give quasi-inverse equivalences between $\catac(R)$ and $\catbc(R)$:
$$
\xymatrix@C=15mm{\catbc(R)\ar@<2pt>[r]^-{\Rhom{C}{-}}
&\catac(R).\ar@<2pt>[l]^{\Lotimes{C}{-}}}
$$
\item 
\label{fact260816a2}
$\Lotimes{C}{X}\in\catbc(R)$ if and only if $X\in\catac(R)$.
\item 
\label{fact260816a3}
$\Rhom{C}{X}\in\catac(R)$ if and only if $X\in\catbc(R)$.
\end{enumerate}
\end{fact}

Here are the main results of this section. 

\begin{thm}
\label{210709.1}
Let $X,C\in \D_{\operatorname{b}}(R)$ with $C$ semidualizing, and assume $\dim(R)<\infty$. Then the following conditions are equivalent.
\begin{enumerate}[\rm(i)]
    \item \label{210709.1d}
    $\rhom_R(U^{-1}R,X) \in \cat{B}_{U^{-1}C}(U^{-1}R)$ for all multiplicatively closed $U\subset R$
    \item \label{210709.1c}
    $\rhom_R(R_{\p},X) \in \cat{B}_{C_{\p}}(R_{\p})$ for all primes $\p$
    \item \label{210709.1b}
    $\rhom_R(R_{\m},X) \in \cat{B}_{C_{\m}}(R_{\m})$ for all maximal $\m$
    \item \label{210709.1a}
    $X\in \catbc(R)$
\end{enumerate}
\end{thm}

\begin{proof}
The implication~\eqref{210709.1a}$\implies$\eqref{210709.1d} is the special case $\fa=0$ of
Sather-Wagstaff and Wicklein~\cite[Proposition~5.17(b)]{sather:afc}. The implications
\eqref{210709.1d}$\implies$\eqref{210709.1c}$\implies$\eqref{210709.1b} are trivial.

\eqref{210709.1b}$\implies$\eqref{210709.1c}
Assume that $\rhom_R(R_{\m},X) \in \cat{B}_{C_{\m}}(R_{\m})$ for all maximal $\m$. Let $\p\in\spec$ and fix a maximal $\m$ such that $\p\subseteq \m$. Apply the implication~\eqref{210709.1a}$\implies$\eqref{210709.1d} with the localization $R_{\p}\cong(R_{\m})_{\p_\m}$ to conclude by Hom-tensor ajointness and tensor cancellation that
$$\rhom_R(R_{\p},X) \simeq\Rhom[R_\m]{R_\p}{\Rhom{R_\m}{X}}\in \cat{B}_{C_{\p}}(R_{\p}).$$

\eqref{210709.1c}$\implies$\eqref{210709.1a}
Assume that
$\rhom_R(R_{\p},X) \in \cat{B}_{C_{\p}}(R_{\p})$ for all primes $\p$.

Claim: $\rhom_R(C,X) \in \mathcal{D}_{\text{b}}(R)$. 
Indeed, by assumption, we have $X,C\in\catdb(R)$, so $\sup(\Rhom CX)\leq\sup(X)-\inf(C)<\infty$. Thus, it remains to show that $\inf(\Rhom CX)>-\infty$. Set $\delta=\inf(X)-\dim(R)-\sup(C)>-\infty$. By Corollary~\ref{210928.2}, it suffices to show that $\inf(\Rhom{R_\p}{\Rhom{C}{X}})\geq\delta$ for all $\p$. 
Hom-tensor adjointness and tensor-cancellation imply that
\begin{align*}
	\rhom_{R_{\p}}(C_{\p},\rhom_R(R_{\p},X))
		&\simeq \rhom_R(R_{\p},\rhom_R(C,X))
\end{align*}
so it suffices to show that $\inf(\rhom_{R_{\p}}(C_{\p},\rhom_R(R_{\p},X)))\geq\delta$ for all $\p$.
To this end, since $X\in\catdb(R)$ and $\pd_R(R_\p)<\dim(R)$, we have 
\begin{equation}\label{eq260703e}
\inf(\Rhom{R_\p}{X}\geq\inf(X)-\pd_R(R_\p)\geq\inf(X)-\dim(R).
\end{equation}
By~\cite[Proposition~4.8(c)]{christensen:scatac}, the assumption $\rhom_R(R_{\p},X) \in \cat{B}_{C_{\p}}(R_{\p})$ explains the first step in the next display
\begin{align*}
\inf(\Rhom[R_\p]{C_\p}{\rhom_R(R_{\p},X)})
&\geq\inf(\rhom_R(R_{\p},X))-\sup(C_\p)\\
&\geq\inf(X)-\dim(R)-\sup(C)\\
&=\delta.
\end{align*}
The second step is by~\eqref{eq260703e},
and the third step is the definition of $\delta$.
This establishes the claim

It remains to show that the natural morphism $\xi\colon  C\lotimes_R \rhom_R(C,X) \to X$ in $\catd(R)$ is an isomorphism. To this end, as $\rhom_R(R_{\p},X)\in \cat{B}_{C_{\p}}(R_{\p})$, the morphism
\[
	\xi': C_{\p} \lotimes_{R_{\p}} \rhom_{R_{\p}}(C_{\p}, \rhom_R(R_{\p},X))\to \rhom_R(R_{\p},X)
\]
is an isomorphism for all $\p$. Consider the following commutative diagram of natural morphisms in $\catd(R)$.
$$\xymatrix{
C_{\p}\!\lotimes_{R_{\p}} \!\rhom_{R_{\p}}(C_{\p},\rhom_R(R_{\p},X))\ar[r]^-\simeq_-{\xi'}\ar[d]_\simeq & \rhom_R(R_{\p},X)\\
			C\lotimes_R \rhom_R(C,\rhom_R(R_{\p},X))\ar[d]_\simeq \\
C\lotimes_R\rhom_R(R_{\p},\rhom_R(C,X)) \ar[r]^-\simeq & \rhom_R(R_{\p},C\!\lotimes_R \!\rhom_R(C,X))\ar[uu]_-{\Rhom{R_\p}{\xi}}
}$$
From the  diagram, we conclude that $\rhom_R(R_{\p},\xi)$ is an isomorphism for all $\p$. In the distinguished triangle $C\lotimes_R \rhom_R(C,X) \xra{\xi} X\to Y\to$ in $\catd(R)$ we conclude that $\Rhom{R_\p}{Y}\simeq 0$ for all $\p$. It follows that $\Rhom{\kappa(\p)}{Y}\simeq\Rhom{\kappa(\p)}{\Rhom{R_\p}{Y}}\simeq 0$
for all $\p$, so $\cosupp_R(Y)=\emptyset$. Thus, $Y\simeq 0$, so $\xi$ is an isomorphism.
\end{proof}

\begin{thm}
\label{210914.1}
Let $X,C\in \D_{\operatorname{b}}(R)$ with $C$ semidualizing, and assume $\dim(R)<\infty$. Then the following conditions are equivalent.
\begin{enumerate}[\rm(i)]
    \item \label{210914.1d}
    $\rhom_R(U^{-1}R,X) \in \cat{A}_{U^{-1}C}(U^{-1}R)$ for all multiplicatively closed $U\subset R$
    \item \label{210914.1c}
    $\rhom_R(R_{\p},X) \in \cat{A}_{C_{\p}}(R_{\p})$ for all primes $\p$
    \item \label{210914.1b}
    $\rhom_R(R_{\m},X) \in \cat{A}_{C_{\m}}(R_{\m})$ for all maximal $\m$
    \item \label{210914.1a}
    $X\in \catac(R)$
\end{enumerate}
\end{thm}

\begin{proof}
The implications
\eqref{210914.1a}$\implies$\eqref{210914.1d}$\implies$\eqref{210914.1c}$\iff$\eqref{210914.1b} follow as in the proof of Theorem~\ref{210709.1}.

\eqref{210914.1c}$\implies$\eqref{210914.1a}
Assume that $\rhom_R(R_{\p},X) \in \cat{A}_{C_{\p}}(R_{\p})$ for all $\p$. 
To show that $X\in\catac(R)$, 
by Foxby equivalence~\ref{fact260816a}\eqref{fact260816a2} it suffices to show that $\Lotimes CX\in\catbc(R)$. To this end, by Theorem~\ref{210709.1} it suffices to show that $\Lotimes CX\in\catdb(R)$ and $\rhom_R(R_{\p},C\lotimes_R X)\in\catb_{C_\p}(R_\p)$ for all $\p$.

Let $\p\in\spec$. The assumption  $\rhom_R(R_{\p},X) \in \cat{A}_{C_{\p}}(R_{\p})$ implies that 
$\Lotimes[R_\p]{C_\p}{\rhom_R(R_{\p},X)} \in \cat{B_{C_{\p}}}(R_{\p})$ by Foxby equivalence~\ref{fact260816a}\eqref{fact260816a2}. By tensor cancellation and evaluation~\cite[Proposition 2.2 (vi)]{christensen:apac} we  have
\begin{equation}\label{eq260703f}
    \rhom_R(R_{\p},C\lotimes_R X)\simeq 	C_{\p} \lotimes_{R_{\p}} \rhom_R(R_{\p},X)\in \cat{B_{C_{\p}}}(R_{\p})
\end{equation}
Next, we have $\inf(\Lotimes CX)\geq\inf(C)+\inf(X)\geq -\infty$, so it remains to show that $\sup(\Lotimes CX)<\infty$. 
To this end, \eqref{eq260703f} gives the first step of the next sequence.
\begin{align*}
\sup(\rhom_R(R_{\p},C\lotimes_R X))
&=\sup(C_{\p} \lotimes_{R_{\p}} \rhom_R(R_{\p},X))\\
&\leq\sup(C_{\p}) +\sup(\rhom_R(R_{\p},X))\\
&\leq\sup(C) +\sup(X)
\end{align*}
The second step is from~\cite[Proposition~4.8(a)]{christensen:scatac}.
An application of Corollary~\ref{210928.2} gives $\sup(\Lotimes CX)\leq\sup(C)+\sup(X)+\dim(R)<\infty$, as desired.
\end{proof}

The versions of Theorems~\ref{210709.1} and~\ref{210914.1} for $\Lotimes{R_\p}{-}\simeq(-)_\p$ are much easier to prove and do not require $\dim(R)$ to be finite. 
They are proved in~\cite[Theorems~5.13 and~5.15]{sather:afc}, using the language of $\fa$-adic Foxby classes; the versions documented next are the cases $\fa=0$. One can also give direct proofs using techniques from~\cite[Secton~5]{christensen:scatac} that require much less technology.

\begin{prop}
\label{210709.1'}
Let $X,C\in \D_{\operatorname{b}}(R)$ with $C$ semidualizing. Then the following conditions are equivalent.
\begin{enumerate}[\rm(i)]
    \item \label{210709.1'd}
    $\Lotimes{U^{-1}R}{X} \in \cat{B}_{U^{-1}C}(U^{-1}R)$ for all multiplicatively closed $U\subset R$
    \item \label{210709.1'a}
    $\Lotimes{R_{\p}}{X} \in \cat{B}_{C_{\p}}(R_{\p})$ for all primes $\p$
    \item \label{210709.1'b}
    $\Lotimes{R_{\m}}{X} \in \cat{B}_{C_{\m}}(R_{\m})$ for all maximal $\m$
    \item \label{210709.1'c}
    $X\in \catbc(R)$
\end{enumerate}
\end{prop}

\begin{prop}
\label{210914.1'}
Let $X,C\in \D_{\operatorname{b}}(R)$ with $C$ semidualizing. Then the following conditions are equivalent.
\begin{enumerate}[\rm(i)]
     \item \label{210914.1'd}
    $\Lotimes{U^{-1}R}{X} \in \cat{A}_{U^{-1}C}(U^{-1}R)$ for all multiplicatively closed $U\subset R$
   \item \label{210914.1'a}
        $\Lotimes{R_{\p}}{X} \in  \cat{A}_{C_{\p}}(R_{\p})$ for all primes $\p$
    \item \label{210914.1'b}
        $\Lotimes{R_{\p}}{X} \in  \cat{A}_{C_{\m}}(R_{\m})$ for all maximal $\m$
    \item \label{210914.1'c}
    $X\in \catac(R)$
\end{enumerate}
\end{prop}

We do not know how to remove the finiteness assumptions on $\dim(W)$ and $\dim(R)$ in Sections~\ref{sec260518c}--\ref{sec260815a}. This limitation appears in other relevant sources like~\cite{nakamura:msfcrc}, so we are in good company. For the record, though, we pose the following.

\begin{question}
    Do the results of Sections~\ref{sec260518c}--\ref{sec260815a} that assume $\dim(W)<\infty$ or  $\dim(R)<\infty$ hold without those assumptions if $R$ satisfies any of the following conditions?
\begin{enumerate}[\rm(a)]
    \item $R$ is the ring in Construction~\ref{con171018a}
    \item $|R|<\aleph_\omega$
    \item $\pd_R(R_\m)<\infty$ for all maximal $\m$, i.e., $\pd_R(R_\p)<\infty$ for all prime $\p$
\end{enumerate}
\end{question}

\section{CI-Hom-Injective Dimension}\label{sec260815b}

We conclude this paper with a non-local version of our CI-Hom-injective dimension from~\cite{sather:cihid}. The main result here is Theorem~\ref{thm260816a}, which gives a version of Foxby equivalence~\ref{fact260816a} for this construction.  
To start, here is the local version.

\begin{defn}
\label{181108:1}
	Assume that $(R,\m)$ is local.
    Recall that a \emph{quasi-deformation} of $R$ is a diagram of local ring homomorphisms $R\to R'\from Q$ such that $R'/\m R'$ is regular and $R'\cong Q/\langle\bf f\rangle$ where $\bf$ is a $Q$-regular sequence. We let $\Delta(R)$ denote the class of all quasi-deformations of $R$.
    
    Let $X\in \D_{\text{b}}(R)$. The \emph{complete intersection Hom  injective dimension} of $X$ is
	\[
		\cihom\id_R(X) = \inf_{\Delta(R)}\{\id_Q(X^{\varphi}) - \pd_Q(R')\}
	\]
where $\id$ and $\pd$ are injective dimension and projective dimension, respectively,  $X^\vf=\Rhom{R'}{X}$, and the infimum is taken over all quasi-deformations $R\xra{\varphi} R' \from Q$ in $\Delta(R)$. It is worth noting our conventions about homological dimensions: if $Y\in\catd(R)$ satisfies $\id_R(Y)<\infty$ or $\pd_R(Y)<\infty$, then $Y\in\catdb(R)$.
\end{defn}

The non-local CI-Hom-injective dimension is defined next. Note that we make no \emph{a priori} assumptions about the projective dimensions of the localizations $R_{\m}$.
If they happen to be infinite (as in Theorem~\ref{thm171015a}) and that makes $\Rhom{R_{\m}}{X})$ unbounded, then so be it. 

\begin{defn}\label{defn171022a}
For a complex $X\in\catdb(R)$, define
the \emph{complete intersection Hom  injective dimension} of $X$ to be
$$\homciid_R(X)=\sup_{\m}\{\homciid_{R_\m}(\Rhom{R_{\m}}{X})\}$$
where the supremum is taken over all maximal ideals $\m$.
We let $\cihom\cati(R)$ denote the class of all $X\in\catdb(R)$ with $\homciid_R(X)<\infty$. 
\end{defn}

Next, we document some basic properties of this notion, beginning with a non-local version of~\cite[Remark~3.2]{sather:cihid}.

\begin{prop}\label{prop171022e}
Let $X\in\catdb(R)$.
Then $\homciid_R(X)=-\infty$ if and only if $X\simeq 0$.
\end{prop}

\begin{proof}
If $X\simeq 0$, then $\Rhom{R_{\m}}X\simeq 0$ for all $\m$.
It follows that for all $\m$ we have $\homciid_R(\Rhom{R_{\m}}X)=-\infty$,
so $\homciid_R(X)=\sup\{-\infty\}=-\infty$.

Conversely, assume that $\homciid_R(X)=-\infty$.
It follows that we must have $\homciid_R(\Rhom{R_{\m}}X)=-\infty$ for all $\m$,
so $\Rhom{R_{\m}}X\simeq 0$ for all $\m$ by~\cite[Remark~3.2]{sather:cihid}.
Thus, the faithfully flat $R$-module $G=\bigoplus_{\m}R_{\m}$ satisfies
$$\textstyle\Rhom{G}X\simeq\prod_{\m}\Rhom{R_{\m}}X\simeq 0.$$
Since $\supp_R(G)=\spec$, 
we have 
$$\emptyset
=\cosupp_R(\Rhom{G}{X})
=\cosupp_R(X)
$$
so $X\simeq 0$; see, e.g., \cite[Propositions~4.7(a) and~4.10]{sather:scc}.
\end{proof}

\begin{prop}\label{prop171022ez}
For a complex $X\in\catdb(R)$, we have
$$\homciid_R(X)=\sup_{\p}\{\homciid_{R_\p}(\Rhom{R_{\p}}{X})\}$$
where the supremum is taken over all prime ideals $\p$.
\end{prop}

\begin{proof}
The first and last steps in the next display are by definition.
\begin{align*}
\homciid_R(X)
&=\sup_{\m}\{\homciid_{R_\m}(\Rhom{R_{\m}}{X})\}\\
&\leq\sup_{\p}\{\homciid_{R_\p}(\Rhom{R_{\p}}{X})\}\\
&\leq\sup_{\m}\{\homciid_{R_\m}(\Rhom{R_{\m}}{X})\}\\
&=\homciid_R(X)
\end{align*}
The second step follows from the fact that the second supremum is taken over a larger set than the first one.
The third step follows from~\cite[Proposition~3.9]{sather:cihid}.
\end{proof}

The appearance of $\Rhom{R_\p}{X}$ here connects this section to the previous ones. Our next result makes the connection stronger.

\begin{thm}\label{thm260815a}
Assume that $\dim(R)<\infty$, and let $X \in\catdb(R)$ be such that $\homciid_R(X)<\infty$. Then $X\in\catbc (R)$ for
each semidualizing $R$-complex $C$; that is, $\cihom\cati(R)\subseteq\catbc(R)$.
\end{thm}

\begin{proof}
Let $C$ be a semidualizing $R$-complex.
The assumption $\homciid_R(X)<\infty$ implies that $\homciid_R(\Rhom{R_\m}{X})<\infty$ for all maximal $\m$, by definition, so~\cite[Theorem~3.7]{sather:cihid} says that 
$\rhom_R(R_{\m},X) \in \catb_{C_{\m}}(R_{\m})$ for all maximal $\m$, and
Theorem~\ref{210709.1}
gives $X\in \catbc(R)$, as desired.
\end{proof}

\begin{disc}
\label{disc260815a}
Given a semidualizing $R$-complex $C$, Foxby equivalence~\ref{fact260816a}\eqref{fact260816a3} tells us that an $R$-complex $X\in\catdb(R)$ is in $\catbc(R)$ if and only if $\Rhom{C}{X}\in\catac(R)$.
When $\dim(R)<\infty$, this says that the subclass $\cihom\cati(R)\subseteq\catbc(R)$ is equivalent to a subclass $\text{\fbox{$\star$}}\subseteq\catac(R)$, as in the following diagram.
\begin{equation}
\begin{aligned}
\xymatrix@C=15mm{
\catbc(R)\ar@<2pt>[r]^-{\Rhom{C}{-}}
&\catac(R)\ar@<2pt>[l]^{\Lotimes{C}{-}}
\\
\cihom\cati(R)\ar[u]^\subseteq
\ar@<2pt>[r]^-{\Rhom{C}{-}}
&\ar@<2pt>[l]^-{\Lotimes{C}{-}}
\text{\fbox{$\star$}}\ar[u]_\subseteq
}
\end{aligned}
\end{equation}
The remainder of the paper is devoted to  identifying the mystery class \fbox{$\star$}; see Theorem~\ref{thm260816a} below.
\end{disc}

\begin{defn}[\protect{Totushek~\cite[Definition~3.1(c)]{totushek:hdsc}}]\label{defn260815a}
Let $X,C\in\catdb(R)$ with $C$ semidualizing, and set
$$
\icid_R(X)
=\sup(C)+\id_R(\Lotimes{C}{X}).
$$
We let $\catic(R)$ denote the class of all $X\in\catdb(R)$ such that $\icid_R(X)$, i.e., such that $\id_R(\Lotimes{C}{X})<\infty$.
\end{defn}

\begin{defn}
\label{181108:1'}
	Assume that $R$ is local,
    and let $C,X\in \D_{\text{b}}(R)$ with $C$ semidualizing. 
    Let $\Delta_C(R)$ denote the class of all quasi-deformations $R\to R'\from Q$ paired with a semidualizing $Q$-complex $B$ such that $\Lotimes[Q]{R'}{B}\simeq\Lotimes{R'}C$ in $\catd(R')$.
    
    The \emph{complete intersection Hom  $\catic$-injective dimension} of $X$ is
	\[
		\cihom\catic\operatorname{-}\id_R(X) = \inf_{\Delta_C(R)}\{\ibid_Q(X^{\varphi}) - \pd_Q(R')\}-\sup(C)
	\]
where $X^\vf=\Rhom{R'}{X}$ and the infimum is taken over all pairs
in $\Delta_C(R)$, i.e.,
over all quasi-deformaions $R\xra{\varphi} R' \from Q$ and all semidualizing $Q$-complexes $B$ such that $\Lotimes[Q]{R'}{B}\simeq\Lotimes{R'}C$ in $\catd(R')$
\end{defn}

Here is a technical result for use in Theorem~\ref{190130.2} below.

\begin{lem}
\label{140625:1}
Let $R$ be a local ring and let $R\xra{\phi} R'\xla{\psi} Q$ be a quasi-deformation such that there exists a semidualizing $Q$-complex $B$ such that $R'\lotimes_R C \simeq R'\lotimes_Q B$. Then $\sup(C) = \sup(B)$.
\end{lem}

\begin{proof}
	First observe that since $\phi$ is faithfully flat and since $R'\lotimes_R C \simeq R'\lotimes_Q B$, we have $\sup(C) = \sup(R'\lotimes_RC) = \sup(R'\lotimes_Q B)$. Therefore it suffices to show that $\sup(R'\lotimes_Q B) = \sup(B)$. 

	By \cite[Proposition 5.7 (a)]{christensen:scatac} we have $\amp(R'\lotimes_Q B) = \amp(B)$. Nakayama's Lemma for complexes (as seen in \cite[(1.3.4)]{christensen:scatac}) now implies that 
		\[
			\inf(R'\lotimes_Q B) = \inf(R') + \inf(B) = \inf(B).
		\]
	Therefore we have the following equalities
	\[
		\sup(R'\lotimes_Q B) = \amp(R'\lotimes_Q B) + \inf(R'\lotimes_Q B) = \amp(B) + \inf(B) = \sup(B).\qedhere
	\]
\end{proof}

Assume that $R$ is local, and let $C,X\in\catdb(R)$ be such that $C$ is semidualizing. If $\homciid(X)<\infty$, then $\homciid(X)=\id_Q(\Rhom{R'}{X})-\pd_Q(R')$ for some quasi-deformation $R\xra\vf R'\from Q$ in $\Delta(R)$. The next result says, moreover, that $\homciid(X)$ can be computed using a quasi-deformation from $\Delta_C(R)$.

\begin{lem}
\label{140625:5}
Assume that $R$ is local, and let $C,X\in\catdb(R)$ be such that $C$ is semidualizing. 
Then
\begin{equation}
\label{eq260823a}
\cihom\id_R(X)=\inf_{\Delta_C(R)}\{\id_Q(X^\vf)-\pd_Q(R')\}.
\end{equation}
\end{lem}

\begin{proof}
In the following sequence, the equality is by definition
$$
\inf_{\Delta_C(R)}\{\id_Q(X^\vf)-\pd_Q(R')\}
\geq\inf_{\Delta(R)}\{\id_Q(X^\vf)-\pd_Q(R')\}=\cihom\id_R(X).
$$
and the inequality is routine because each quasi-deformation in $\Delta_C(R)$ appears in $\Delta(R)$. 
In particular, equation~\eqref{eq260823a} is routine when $\cihom\id_R(X)=\infty$.
So, assume for the rest of the proof that $\homciid(X)<\infty$.
Then $\homciid(X)=\id_Q(\Rhom{R'}{X})-\pd_Q(R')$ for some quasi-deformation $R\xra\vf R'\from Q$ in $\Delta(R)$. 
It is straightforward to show that the natural diagram
$R\xra{\grave\vf}\widehat{R'}\from \widehat Q$ is also a quasi-deformation of $R$ such that $\pd_{\comp Q}(\widehat{R'})=\pd_Q(R')$. Since $\comp Q$ is complete, there is a semidualizing $\comp Q$-complex $B$ such that $\Lotimes[\comp Q]{B}{\widehat{R'}}\simeq\Lotimes{\widehat{R'}}{C}$ by~\cite[Proposition~4.2]{frankild:sdcms}. 
As in the proof of~\cite[Theorem!3.3(a)]{sather:cihid}, we apply~\cite[Lemma~A.1]{sather:cihid}
we obtain
\begin{align*}
\id_{\comp Q}(\Rhom{\widehat{R'}}{X})
&=\id_{\comp Q}(\Rhom[Q]{\comp Q}{\Rhom{R'}X})
\\
&\leq\id_Q(\Rhom{R'}{X})\\
&<\infty.
\end{align*}
This shows that 
$$
\inf_{\Delta_C(R)}\{\id_Q(X^\vf)-\pd_Q(R')\}
\leq\inf_{\Delta(R)}\{\id_Q(X^\vf)-\pd_Q(R')\}=\cihom\id_R(X).
$$
With the first display in the proof, this establishe~\eqref{eq260823a}.
\end{proof}

The non-local CI-Hom-$\catic$-injective dimension is defined next. 

\begin{defn}\label{defn171022a'}
Let $C,X\in\catdb(R)$ with $C$ semidualizing, and define
the \emph{complete intersection Hom  $\catic$-injective dimension} of $X$ to be
$$\cihom\catic\operatorname{-}\id_R(X)=\sup_{\m}\{\cihom\cati_{C_\m}\operatorname{-}\id_{R_\m}(\Rhom{R_{\m}}{X})\}$$
where the supremum is taken over all maximal ideals $\m$.
We let $\cihom\catic(R)$ denote the class of all $X\in\catdb(R)$ with $\cihom\catic\operatorname{-}\id_R(X)<\infty$. 
\end{defn}

The following three theorems comprise the proof of our main result~\ref{thm260816a}.

\begin{thm}\label{190130.2}
Let $C,X \in\catdb(R)$ with $C$ semidualizing. 
Then 
$\cihom\id_R(X)<\infty$ if and only if 
$\cihom\icid_R(\Rhom{C}{X})<\infty$; moreover, we have
    \begin{equation}\label{eq260816a}
    \cihom\id_R(X)=\cihom\icid_R(\rhom_R(C,X)).
    \end{equation} 
\end{thm}

\begin{proof}
Case 1: $R$ is local. 
Consider a
quasi-deformation $R\xra\vf R'\from Q$ paired with a semidualizing $Q$-complex $B$ such that $\Lotimes[Q]{R'}{B}\simeq\Lotimes{R'}C$ in $\catd(R')$.
Hom-tensor adjointness gives the following isormorphisms
\begin{align*}
\Rhom{C}{X}^\vf
&\simeq\Rhom{R'}{\Rhom{C}{X}}\\
&\simeq\Rhom{\Lotimes{R'}{C}}{X}\\
&\simeq\Rhom{\Lotimes[Q]{R'}{B}}{X}\\
&\simeq\Rhom[Q]{B}{\Rhom{R'}{X}}\\
&\simeq\Rhom[Q]{B}{X^\vf}.
\end{align*}
It follows that
\begin{align*}
\ibid_Q(\Rhom{C}{X}^\vf)
&=\ibid_Q(\Rhom[Q]{B}{X^\vf})
=\sup(B)+\id_Q(X^\vf).
\end{align*}
This explains the second equality in the next sequence.
\begin{align*}
\cihom\catic\operatorname{-}\id_R(\Rhom{C}{X})\hspace{-1.5cm}\\
&= \inf_{\Delta_C(R)}\{\ibid_Q(\Rhom{C}{X}^{\varphi}) - \pd_Q(R')\}-\sup(C)\\
&= \inf_{\Delta_C(R)}\{\sup(B)+\id_Q(X^\vf) - \pd_Q(R')\}-\sup(C)\\
&= \inf_{\Delta_C(R)}\{\sup(C)+\id_Q(X^\vf) - \pd_Q(R')\}-\sup(C)\\
&= \inf_{\Delta_C(R)}\{\id_Q(X^\vf) - \pd_Q(R')\}
\\
&= \inf_{\Delta(R)}\{\id_Q(X^\vf) - \pd_Q(R')\}
\\
&=\cihom\id_R(X)
\end{align*}		 
The first and last equalities are
by definition, the third one is by Lemma~\ref{140625:1},
and the fifth one is by Lemma~\ref{140625:5}; see also~\cite[Theorem~3.3(a)]{sather:cihid}.
This concludes the proof in the local case.

Case 2: the general case.
Hom-tensor adjointness yet again gives the following
\begin{align*}
\Rhom[R_\m]{C_\m}{\Rhom{R_\m}{X}}
&\simeq\Rhom{C_\m}{X}\\
&\simeq\Rhom{\Lotimes{R_\m}C}{X}\\
&\simeq\Rhom{R_\m}{\Rhom{C}{X}}
\end{align*}
which gives the second
equality in the next display
\begin{align*}
\cihom\icid_R(\rhom_R(C,X)) \hspace{-1.6cm}\\
&=\sup_{\m}\{\cihom\cati_{C_\m}\operatorname{-}\id_{R_\m}(\Rhom{R_{\m}}{\rhom_R(C,X)})\}
\\
&=\sup_{\m}\{\cihom\cati_{C_\m}\operatorname{-}\id_{R_\m}(\Rhom[R_\m]{C_\m}{\Rhom{R_\m}{X}})\}
\\
&=\sup_{\m}\{\homciid_{R_\m}(\Rhom{R_\m}{X})\}
\\
&= \cihom\id_R(X).
\end{align*}
The first and last equalities are by definition; the third one is by the local case.
\end{proof}

\begin{thm}\label{190130.2'}
Let $C,X \in\catdb(R)$ with $C$ semidualizing 
and assume  $\dim(R)<\infty$ and $\cihom\icid_R(X)<\infty$. Then $X \in \catac(R)$.
\end{thm}

\begin{proof}
Case 1: $R$ is local.
	By assumption in this case, there is a quasi-deformation $R\xra{\varphi} R' \from Q$ and a semidualizing $Q$-complex $B$ such that $\cati_B\operatorname{-}\id_Q(X^{\varphi}) < \infty$. Hence by definition, $\id_Q(B\otimes_Q X^{\varphi}) < \infty$. 
    By~\cite[proposition~4.4]{christensen:scatac}, it follows that $B\lotimes_Q X^{\varphi} \in \catb_B(Q)$. Then by Foxby equivalence~\ref{fact260816a}\eqref{fact260816a2},  we have $X^{\varphi} \in \cata_B(Q)$. Argue as in the proof of~\cite[Theorem~3.7]{sather:cihid} to conclude that $X\in \cata_C(R)$.

Case 2: the general case.
By definition, the assumption
$\cihom\icid_R(X)<\infty$ implies  $\cihom\cati_{C_\m}\operatorname{-}\id_{R_\m}(\Rhom{R_{\m}}{X})<\infty$
for all maximal $\m$. The local case implies that $\Rhom{R_{\m}}{X}\in\cata_{C_\m}(R_\m)$ for all $\m$, so $X\in\catac(R)$ by Theorem~\ref{210914.1} since $\dim(R)<\infty$.
\end{proof}

\begin{thm}\label{190130.2''}
Let $C,X \in\catdb(R)$ with $C$ semidualizing 
and assume  $\dim(R)<\infty$. Then 
$\cihom\id_R(C\lotimes_R X)<\infty$
if and only if $\cihom\icid_R(X)<\infty$; moreover
\begin{equation}\label{eq260816b} \cihom\id_R(C\lotimes_R X)=\cihom\icid_R(X).
\end{equation} 
\end{thm}

\begin{proof}
It suffices to establish~\eqref{eq260816b}.

$(\geq)$ For this inequality, assume without loss of generality  
$\cihom\id_R(C\lotimes_R X)<\infty$.
Theorem~\ref{thm260815a} implies that $\Lotimes{C}{X}\in\catbc(R)$ since $\dim(R)<\infty$, so Foxby equivalence~\ref{fact260816a}\eqref{fact260816a2} yields $X\in\catac(R)$. This explains the first step in the next display, and the second step is from~\eqref{eq260816a}.
\begin{align*}
\cihom\icid_R(X)
&=\cihom\icid_R(\Rhom{C}{\Lotimes{C}{X}})
\\
&=\homciid_R(\Lotimes{C}{X})
\end{align*}

$(\leq)$ For this inequality, assume without loss of generality  
$\cihom\icid_R(X)<\infty$.
Theorem~\ref{190130.2'} implies that  $X\in\catac(R)$ since $\dim(R)<\infty$; in particular, $\Lotimes{C}{X}\in\catdb(R)$. This explains the first step in the next display.
\begin{align*}
\cihom\icid_R(X)
&=\cihom\icid_R(\Rhom{C}{\Lotimes{C}{X}})
\\
&=\homciid_R(\Lotimes{C}{X})
\end{align*}
The second step is from~\eqref{eq260816a}
\end{proof}

We next identify the  class \fbox{$\star$} from Remark~\ref{disc260815a} in the main result of this section.

\begin{thm}[Foxby equivalence]
\label{thm260816a}
Assume that $\dim(R)<\infty$.
\begin{enumerate}[\rm(a)]
    \item \label{thm260816a1}
The functors $\Lotimes{C}{-}$ and $\Rhom{C}{-}$ give quasi-inverse equivalences between $\cihom\cati(R)$ and $\cihom\catic(R)$:
\begin{equation}
\begin{aligned}
\xymatrix@C=15mm{
\catbc(R)\ar@<2pt>[r]^-{\Rhom{C}{-}}
&\catac(R)\ar@<2pt>[l]^{\Lotimes{C}{-}}
\\
\cihom\cati(R)\ar[u]^\subseteq
\ar@<2pt>[r]^-{\Rhom{C}{-}}
&\ar@<2pt>[l]^{\Lotimes{C}{-}}
\cihom\catic(R).\ar[u]_\subseteq
}
\end{aligned}
\label{diagram260815a}
\end{equation}
\item \label{thm260816a2}
$\Lotimes{C}{X}\in\cihom\cati(R)$ if and only if $X\in\cihom\catic(R)$.
\item \label{thm260816a3}
$\Rhom{C}{X}\in\cihom\catic(R)$ if and only if $X\in\cihom\cati(R)$.
\end{enumerate}
\end{thm}

\begin{proof}
Combine Foxby equivalence~\ref{fact260816a} with Theorems~\ref{thm260815a} and~\ref{190130.2}--\ref{190130.2''}.
\end{proof}


\section*{Use of Artificial Intelligence (AI)}
No AI was used for this paper, neither in conducting the research, nor in writing/editing the manuscript.

\section*{Acknowledgements}
We are grateful to Lars W.\ Christensen, Tsutomu Nakamura, and Peder Thompson for helpful feedback about this work.

\providecommand{\bysame}{\leavevmode\hbox to3em{\hrulefill}\thinspace}
\providecommand{\MR}{\relax\ifhmode\unskip\space\fi MR }
\providecommand{\MRhref}[2]{%
  \href{http://www.ams.org/mathscinet-getitem?mr=#1}{#2}
}
\providecommand{\href}[2]{#2}

\end{document}